\documentclass[11pt]{amsart}

\usepackage[T1]{fontenc}
\usepackage[utf8]{inputenc}
\usepackage{lmodern}
\usepackage[a4paper,margin=2.6cm]{geometry}
\usepackage{amssymb,mathtools}
\usepackage{booktabs}
\usepackage{enumitem}
\usepackage{microtype}
\usepackage{placeins}
\usepackage[colorlinks=true,allcolors=blue]{hyperref}

\hypersetup{
  pdftitle={Convex extraction and boundary determinants of order-ideal polynomials,
            with applications to type A friezes and alternating sign matrices},
  pdfauthor={Takeyoshi Kogiso},
  pdfkeywords={cluster algebras, F-polynomials, order ideals, Conway-Coxeter friezes,
               alternating sign matrices, boundary determinants, q-rationals}}

\theoremstyle{plain}
\newtheorem{theorem}{Theorem}[section]
\newtheorem{proposition}[theorem]{Proposition}
\newtheorem{corollary}[theorem]{Corollary}
\newtheorem{lemma}[theorem]{Lemma}
\theoremstyle{definition}
\newtheorem{definition}[theorem]{Definition}
\newtheorem{example}[theorem]{Example}
\newtheorem{question}[theorem]{Question}
\theoremstyle{remark}
\newtheorem{remark}[theorem]{Remark}

\setlist[enumerate,1]{label=\textup{(\roman*)},leftmargin=2.6em}
\setlist[itemize,1]{leftmargin=2.2em}

\newcommand{\J}{\mathcal{J}}              
\newcommand{\B}{\mathcal{B}}              
\newcommand{\T}{\mathcal{T}}              
\newcommand{\Rst}{\mathcal{R}}            
\newcommand{\Sst}{\mathcal{S}}            
\newcommand{\Z}{\mathbb{Z}}
\newcommand{\Q}{\mathbb{Q}}
\newcommand{\dn}{\mathord{\downarrow}}
\newcommand{\up}{\mathord{\uparrow}}
\newcommand{\ind}{\mathbf{1}}
\newcommand{\op}{\mathrm{op}}
\DeclareMathOperator{\ev}{ev}
\DeclareMathOperator{\nor}{nor}
\DeclareMathOperator{\inv}{inv}
\DeclareMathOperator{\Cov}{Cov}
\DeclareMathOperator{\ASM}{ASM}
\DeclareMathOperator{\SL}{SL}
\DeclareMathOperator{\Gr}{Gr}
\newcommand{\nmin}{n_{\min}}
\newcommand{\bigabs}[1]{\lvert #1\rvert}
\newcommand{\word}[1]{\ensuremath{\begingroup
  \mathcode`\+="002B \mathcode`\-="0200 #1\endgroup}}

\title[Convex extraction and boundary determinants]
{Convex extraction and boundary determinants of order-ideal polynomials,
 with applications to type $A$ friezes and alternating sign matrices}

\author{Takeyoshi Kogiso}
\address{Department of Mathematics, Josai University,
  1-1 Keyakidai, Sakado, Saitama 350-0295, Japan}
\email{kogiso@josai.ac.jp}


\begin{document}

\begin{abstract}
For a finite poset $Q$ let $F_Q=\sum_I y_I$ be the multivariate generating polynomial of its
order ideals. We study two operations on $F_Q$. \emph{Extraction}: the polynomial of every
order-convex subposet is obtained from $F_Q$ by partial differentiations and zero
specializations alone. \emph{Boundary determinant}: the $2\times2$ determinant $K_{ij}(F_Q)$ of
the four boundary-state polynomials at two vertices $i,j$ is expanded over differences of nested
ideals, each weighted by $2^{c-1}$ with $c$ the number of connected components of the difference.
This gives its exact coefficients, coefficientwise non-negativity, a criterion for strict
positivity, and a necessary and sufficient condition for $K_{ij}$ to be a single monomial; for
oriented paths (type $A$ interval $F$-polynomials) it reduces to the monomial
$\prod_{a<k<b}y_k$. As applications, uniform specialization recovers the Morier-Genoud--Ovsienko
$q$-rationals, and normalized entries of the $q$-frieze of an arbitrary polygon triangulation are
extractions from the leaf-to-leaf chord polynomials. For the threshold poset $\Pi_n$ of
alternating sign matrices we prove that every oriented $A_N$ path embeds order-convexly for
$n\ge N+1$ (sharp for the class of all orientations) and tabulate by exhaustive search the exact
minimal order for all orientations with $N\le7$; consequently every interval $F$-polynomial is a
conditional generating function of ASMs defined by corner-sum conditions. Finally the
Robbins--Rumsey $\lambda$-determinant is rewritten in the corner-sum coordinates of the same
threshold variables, and the two weight systems are carefully distinguished.
\end{abstract}

\maketitle

\section{Introduction}

The order-ideal interpretation of type $A$ cluster $F$-polynomials is classical: it follows from
the quiver Grassmannian formula \cite{DWZ}, the snake-graph matching formulas
\cite{MS,MSW1,MSW2,CS}, and the crossing-poset formula of Pilaud--Reading--Schroll \cite{PRS}. The
closure theorem of Morier-Genoud and Ovsienko \cite{MGO} identifies rank polynomials of fences
with numerators and denominators of $q$-rationals; rank polynomials and rank matrices of fences
are studied in \cite{KOR,KO}. Intervals $[L,V\setminus U]$ of a distributive lattice $\J(Q)$ are
classically isomorphic to $\J(V\setminus(L\cup U))$ \cite[Sect.~3.4]{StanleyEC1}, and the
correspondence between alternating sign matrices (ASMs), monotone triangles and order ideals of a
tetrahedral poset is due to Striker \cite{Striker}. Friezes and their $q$-analogues are treated in
\cite{CC,MGOfarey,MGOT,NT,KW,IMK}. None of these facts is claimed here as new.

\subsection*{Main results}
The central result is a formula for the boundary determinant.
\begin{enumerate}[label=\textbf{\Alph*.},leftmargin=2.2em]
\item (Theorem~\ref{thm:component}, Corollaries~\ref{cor:endpoint} and~\ref{cor:monomial},
  Proposition~\ref{prop:even}.) For a finite poset $Q$ and distinct $i,j$,
  \[
    K_{ij}(F_Q)=\sum_{\substack{H\subseteq U\text{ ideals}\\
      i,j\text{ in the same component of }\Gamma(U\setminus H)}}
      2^{\kappa(U\setminus H)-1}\,y_H^2\,y_{(U\setminus H)\setminus\{i,j\}}.
  \]
  It has non-negative integer coefficients, each monomial determines its pair $(H,U)$, and
  $K_{ij}$ is strictly positive at positive weights if and only if $i,j$ lie in one connected
  component of the Hasse diagram. For connected $Q$ it is a single monomial if and only if no
  proper order-convex subset connects $i$ and $j$. For an oriented path it is
  $\prod_{a<k<b}y_k$ (the endpoint determinant), and a parity-weighted version holds for even
  boundary sets.
\item (Theorem~\ref{thm:extraction}, Theorem~\ref{thm:reconstruction},
  Proposition~\ref{prop:leafpath}.) Every order-convex subposet polynomial is a
  $D,Z$-extraction of $F_Q$; for paths this reconstructs all interval $F$-polynomials from the
  largest one, and for an arbitrary polygon triangulation whose dual tree has $\ell$ leaves the
  $\binom{\ell}{2}$ leaf-to-leaf chord polynomials are exactly the needed generators.
\item (Theorem~\ref{thm:qfrieze}.) Normalized entries of the $q$-frieze of any triangulation are
  $q$-specializations of extracted polynomials; we give a self-contained proof. The boundary
  determinant specializes to monomial identities parallel to the Euler identity for $q$-continuants
  of \cite{MGO} (Section~\ref{sec:q}).
\item (Theorem~\ref{thm:embedding}, Appendix~\ref{app:search}.) Every oriented path of $N$
  vertices embeds order-convexly into the threshold poset $\Pi_n$ of ASMs of order $n\ge N+1$;
  this is sharp when all orientations must be allowed. For each orientation we give a sufficient
  order $2+\min\{M(\sigma),M(-\sigma)\}$, and for $N\le7$ the exact minimum by exhaustive search
  (the sufficient order is exact for $98$ of the $126$ orientations, and exceeds the minimum by
  $1$ in $26$ of the others and by $2$ in two).
\end{enumerate}

Section~\ref{sec:lambda} relates the Robbins--Rumsey $\lambda$-determinant to the corner-sum form
of the threshold variables; we point out explicitly that this is a reparametrization and that the
weights $(\lambda,1+\lambda)$ are not order-ideal weights.

\subsection*{Conventions}
The coefficients are those of one fixed principal-coefficient seed; the polynomials considered are
$F$-polynomials, not $Y$-variables. The ASM generating polynomial is defined combinatorially, and
no cluster-algebra realization of it is asserted.

\section{Order-ideal polynomials and type \texorpdfstring{$A$}{A}}\label{sec:prelim}

Let $Q$ be a finite poset on $V$. If $Q$ is given by an acyclic quiver, $i\le j$ means $i=j$ or
there is a directed path from $i$ to $j$. An \emph{order ideal} is a subset $I\subseteq V$ such
that $i\le j\in I$ implies $i\in I$. Write $\J(Q)$ for the distributive lattice of ideals, and
$y_I=\prod_{i\in I}y_i$, $y_\emptyset=1$.

\begin{definition}
$F_Q(y)=\sum_{I\in\J(Q)}y_I$ and $F_\emptyset=1$. For $R\subseteq V$, $F_R$ denotes the polynomial
of the induced subposet.
\end{definition}

For an ideal $I$ let $\varepsilon_i\in\{0,1\}$ be the indicator of $i\in I$. For an arrow $i\to j$
the condition on an ideal is $\varepsilon_i\ge\varepsilon_j$; for example,
$F_{1\to2}=1+y_1+y_1y_2$. Principal coefficients are as in \cite{FZ4}; the $F$-polynomial is
obtained by specializing the initial mutable variables to $1$. The symbol $Q$ denotes the
\emph{order} quiver (arrows from smaller to larger); for an order arrow $i\to j$ the
\emph{representation} quiver has the arrow $j\to i$. In the convention of
\cite[Eq.~(1.4)]{DWZ}, $[b_{ij}]_+$ counts arrows from $j$ to $i$, so $b_{ij}=1$, $b_{ji}=-1$ for
an order arrow $i\to j$.

\begin{proposition}\label{prop:typeA}
Let $Q$ be an orientation of the path $1,\dots,N$. The $F$-polynomials of the non-initial cluster
variables of type $A_N$ with respect to the corresponding principal-coefficient seed are exactly
$F_{[a,b]}:=F_{Q|_{[a,b]}}$, $1\le a\le b\le N$. The initial variables have $F$-polynomial $1$.
\end{proposition}

\begin{proof}
Put $G=Q^{\op}$; it is acyclic, so its Jacobian algebra for the zero potential is the path
algebra. By the acyclic categorification of Caldero--Keller \cite{CK} and the Grassmannian formula
\cite[Thm.~5.1]{DWZ}, non-initial cluster variables correspond to indecomposable rigid
$G$-representations, and the $F$-polynomial of $M$ is $\sum_e\chi(\Gr_e(M))\,y^e$. In type $A_N$
the indecomposables are the interval modules $M_{[a,b]}$ (dimension $1$ on $[a,b]$, identity maps
on internal arrows). A subrepresentation is determined by the vertices where it is
$1$-dimensional; since the map along an order arrow $i\to j$ goes from $j$ to $i$, occupying $j$
forces $i$. So the allowed dimension vectors are exactly the ideals of $[a,b]$, each corresponding
Grassmannian is a point, and the others are empty. As a check, $Q\colon1\to2$ gives
$B=\begin{psmallmatrix}0&1\\-1&0\end{psmallmatrix}$, and mutation at $1$ and then at $2$ gives
$F=1+y_1+y_1y_2$.
\end{proof}

\begin{remark}
Equivalently, in the polygon model a non-initial diagonal crossing the initial diagonals
$a,\dots,b$ has $F$-polynomial $F_{[a,b]}$ \cite{FST}; for a general triangulation the same holds
with the crossing poset of the chord \cite{PRS}, see Section~\ref{sec:paths}.
\end{remark}

\section{Extraction of order-convex subposets}\label{sec:extraction}

For multiaffine $G$ put $D_iG=\partial G/\partial y_i$ and $Z_iG=G|_{y_i=0}$. If $G=G_0+y_iG_1$
with $G_0,G_1$ free of $y_i$, then $Z_iG=G_0$ and $D_iG=G_1$. Thus $Z_i$ selects the unoccupied
state of $i$, and $D_i$ the occupied state while removing its weight. For distinct indices these
operators commute; write $D_S=\prod_{i\in S}D_i$ and $Z_T=\prod_{j\in T}Z_j$. For $S\subseteq V$
let $\dn S$ and $\up S$ be the order ideal and the order filter generated by $S$.

\begin{proposition}[Simultaneous deletion]\label{prop:deletion}
Let $S,T\subseteq V$ be disjoint, $L=\dn S$, $U=\up T$, $R=V\setminus(L\cup U)$. Then
\[
  D_SZ_TF_Q=
  \begin{cases}
    y_{L\setminus S}\,F_R, & L\cap U=\emptyset,\\
    0, & L\cap U\ne\emptyset.
  \end{cases}
\]
\end{proposition}

\begin{proof}
The surviving terms are indexed by ideals $I$ with $S\subseteq I$, $I\cap T=\emptyset$, i.e.\
$L\subseteq I\subseteq V\setminus U$. If $L\cap U\ne\emptyset$ there are none. Otherwise
$I\mapsto I\setminus L$ is a bijection onto $\J(R)$ with inverse $H\mapsto L\cup H$: if $v\in H$
and $w\le v$ then $w\notin U$ ($U$ is upward closed), so $w\in L\cup H$. The weight after
differentiation is $y_{L\setminus S}\,y_H$.
\end{proof}

\begin{corollary}\label{cor:single}
$D_iF_Q=y_{(\dn i)\setminus\{i\}}F_{Q\setminus\dn i}$ and $Z_iF_Q=F_{Q\setminus\up i}$. In
particular $D_i$ deletes a minimal element alone and $Z_i$ a maximal element alone (sources and
sinks in the reachability convention).
\end{corollary}

A subset $R\subseteq V$ is \emph{order-convex} if $r,s\in R$ and $r\le v\le s$ imply $v\in R$.

\begin{theorem}[Order-convex extraction]\label{thm:extraction}
For every order-convex $R\subseteq V$ there is a partition $S\sqcup T=V\setminus R$ with
$F_R=D_SZ_TF_Q$. Conversely, after removing the common monomial factor, every nonzero
$D_SZ_TF_Q$ \textup{(}$S,T$ disjoint\textup{)} equals $F_R$ for an order-convex $R$. Thus the
normalized nonzero outputs are exactly the polynomials of order-convex subposets.
\end{theorem}

\begin{proof}
Let $B=\dn R$, $S=B\setminus R$, $T=V\setminus B$. Then $B$ is an ideal. If $v\in S$ and $w\le v$
then $w\in B$; if $w\in R$, there is $r\in R$ with $v\le r$, forcing $v\in R$ by convexity, a
contradiction. So $S$ is an ideal and $T$ a filter, whence $L=S$, $U=T$ in
Proposition~\ref{prop:deletion}. Conversely, $V\setminus(L\cup U)$ is the intersection of a filter
and an ideal, hence convex, and $F_R$ has constant term $1$, so it has no common monomial factor.
\end{proof}

\begin{remark}
The selected ideals form the lattice interval $[L,V\setminus U]\cong\J(R)$; geometrically the
corresponding face of the order polytope $\mathcal{O}(Q)$ is affinely isomorphic to
$\mathcal{O}(R)$ \cite{StanleyPoly}. For a vertex-induced subquiver the reachability order need not
equal the restriction of the order of $Q$; for convex subsets it does. We always use the induced
order.
\end{remark}

\section{The boundary determinant}\label{sec:boundary}

\begin{definition}
For multiaffine $F$ and $i\ne j$ put $x=y_i$, $t=y_j$ and write $F=A+tB+xC+xtE$ with $A,B,C,E$
free of $x,t$, i.e.\ $A=Z_iZ_jF$, $B=Z_iD_jF$, $C=D_iZ_jF$, $E=D_iD_jF$. Set
\[
  \B_{ij}(F)=\begin{pmatrix}A&B\\C&E\end{pmatrix},\qquad
  K_{ij}(F)=\det\B_{ij}(F)=F\,D_iD_jF-(D_iF)(D_jF).
\]
The last equality is a direct expansion; in particular the right-hand side does not depend on
$x,t$.
\end{definition}

\begin{corollary}[Four local diamonds]\label{cor:diamonds}
With $K=K_{ij}(F)$, $x=y_i$, $t=y_j$, for every multiaffine $F$:
\begin{align*}
  F\,D_iD_jF-(D_iF)(D_jF)&=K, & (D_jF)(Z_iF)-F\,Z_iD_jF&=xK,\\
  (D_iF)(Z_jF)-F\,D_iZ_jF&=tK, & F\,Z_iZ_jF-(Z_iF)(Z_jF)&=xtK.
\end{align*}
\end{corollary}

\begin{proof}
Substitute $F=A+tB+xC+xtE$.
\end{proof}

For $H\subseteq U$ in $\J(Q)$, let $\Gamma(U\setminus H)$ be the comparability graph of the induced
subposet $U\setminus H$ and $\kappa(U\setminus H)$ its number of connected components.

\begin{theorem}[Connected-component expansion]\label{thm:component}
Let $Q$ be a finite poset and $i\ne j$. Then
\begin{equation}\label{eq:component}
  K_{ij}(F_Q)=\sum_{\substack{H,U\in\J(Q),\ H\subseteq U\\
    i,j\text{ in the same component of }\Gamma(U\setminus H)}}
    2^{\kappa(U\setminus H)-1}\,y_H^2\,y_{(U\setminus H)\setminus\{i,j\}}.
\end{equation}
In particular $K_{ij}(F_Q)$ has non-negative integer coefficients. At every strictly positive real
specialization it is strictly positive if and only if $i$ and $j$ lie in the same connected
component of the undirected Hasse diagram of $Q$.
\end{theorem}

\begin{proof}
$AE$ enumerates ordered pairs of ideals $(I,J)$ with $I$ containing neither $i$ nor $j$ and $J$
containing both; $BC$ enumerates pairs where $I\ni j$, $I\not\ni i$ and $J\ni i$, $J\not\ni j$. In
both products the boundary variables are removed from the weights.

Fix $H=I\cap J$ and $U=I\cup J$; these are ideals and
$U\setminus H=(I\setminus J)\sqcup(J\setminus I)$. Elements in opposite parts are incomparable,
because the larger of two comparable elements of an ideal forces the smaller into the same ideal.
So each component of $\Gamma(U\setminus H)$ lies entirely in one part. Conversely, assigning each
component independently to one of the two parts gives ideals with intersection $H$ and union $U$: a
predecessor of an element of $U\setminus H$ lies in $U$, and either in $H$ or in the same
component.

The boundary vertices lie in $U\setminus H$. If they lie in different components, each of $AE$ and
$BC$ has exactly $2^{\kappa-2}$ assignments, so the contributions cancel. If they lie in the same
component, $BC$ has none, while $AE$ has $2^{\kappa-1}$ (the common component goes to $J$, the
others are free). All assignments for fixed $(H,U)$ have weight
$y_H^2\,y_{(U\setminus H)\setminus\{i,j\}}$. Taking $AE-BC$ gives \eqref{eq:component}.

If $i,j$ are in different components of the Hasse diagram, no summand exists. If they are in the
same one, $(H,U)=(\emptyset,V)$ contributes a positive term, since the comparability graph and the
Hasse diagram have the same components.
\end{proof}

Write $\ev_qF=F(q,\dots,q)$ for the uniform specialization. Then, over the same index set,
\[
  \ev_qK_{ij}(F_Q)=\sum2^{\kappa(U\setminus H)-1}q^{2|H|+|U\setminus H|-2}.
\]

\begin{corollary}[Endpoint determinant of a path]\label{cor:endpoint}
For any orientation of a path and $a<b$,
\begin{equation}\label{eq:endpoint}
  K_{ab}(F_{[a,b]})=\prod_{a<k<b}y_k.
\end{equation}
\end{corollary}

\begin{proof}
A difference $U\setminus H$ of nested ideals is order-convex, and its comparability graph has the
same components as its induced Hasse graph (saturated chains between comparable elements remain
inside a convex set). The unique path from $a$ to $b$ visits every vertex of $[a,b]$, so the only
contributing pair is $(H,U)=(\emptyset,[a,b])$ with one component.
\end{proof}

\begin{remark}[Transfer-matrix proof]
In the state order $0,1$, put $X_k=\begin{psmallmatrix}1&0\\1&1\end{psmallmatrix}$ if $k\to k+1$,
$X_k=\begin{psmallmatrix}1&1\\0&1\end{psmallmatrix}$ if $k\leftarrow k+1$, and
$Y_k=\operatorname{diag}(1,y_k)$. Then
$\B_{ab}(F_{[a,b]})=X_aY_{a+1}X_{a+1}\cdots Y_{b-1}X_{b-1}$, and \eqref{eq:endpoint} follows from
$\det X_k=1$, $\det Y_k=y_k$. Theorem~\ref{thm:component} shows what replaces this product of
transfer matrices when the path is replaced by a poset with several connecting regions.
\end{remark}

\begin{corollary}[When is the determinant a monomial?]\label{cor:monomial}
Let the Hasse diagram of $Q$ be connected and $i\ne j$. The following are equivalent.
\begin{enumerate}
\item\label{it:mono} $K_{ij}(F_Q)$ is a single monomial;
\item\label{it:convex} no proper order-convex subset of $Q$ contains $i,j$ in the same component of
  its induced Hasse graph;
\item\label{it:extremal} deleting any minimal or maximal element $v\notin\{i,j\}$ disconnects $i$
  from $j$ in the Hasse graph.
\end{enumerate}
In this case $K_{ij}(F_Q)=y_{V\setminus\{i,j\}}$. If $i\le j$, these conditions hold if and only if
$Q=[i,j]$.
\end{corollary}

\begin{proof}
In \eqref{eq:component} a monomial determines $(H,U)$: the exponent-$2$ vertices give $H$, and the
exponent-$1$ vertices together with $i,j$ give $U\setminus H$. Hence distinct pairs give distinct
monomials, and $K_{ij}$ is a single monomial if and only if $(\emptyset,V)$ is the only
contributing pair. Differences of nested ideals are exactly the order-convex sets (proof of
Theorem~\ref{thm:extraction}), so this is \ref{it:convex}. Deleting an extremal element gives a
convex set, hence \ref{it:convex}$\Rightarrow$\ref{it:extremal}. Conversely, a proper convex $R$ is
reached by successively deleting minimal elements of $\dn R\setminus R$ and maximal elements of
$V\setminus\dn R$; the first deleted element is extremal in $Q$ and not in $\{i,j\}\subseteq R$, and
deleting an extremal element does not change the Hasse graph on the rest. If $R$ connects $i,j$,
the first deletion cannot disconnect them, so \ref{it:extremal}$\Rightarrow$\ref{it:convex}. If
$i\le j$, every convex set containing both contains $[i,j]$, which is convex and connected.
\end{proof}

For instance, a poset whose Hasse diagram is a diamond has a monomial boundary determinant for its
bottom and top, so the phenomenon is not exclusive to paths. For disconnected $Q$ and $i,j$ in one
component $Q_0$ one has $K_{ij}(F_Q)=K_{ij}(F_{Q_0})\prod_{C\ne Q_0}F_C^2$, the product being over
the other components.

\begin{proposition}[Even boundary sets]\label{prop:even}
For a nonempty $A\subseteq V$ let
\[
  E_A=\frac12\sum_{I,J\in\J(Q)}y_Iy_J\prod_{a\in A}\bigl(\ind_{a\in J}-\ind_{a\in I}\bigr).
\]
Then $E_{\{i,j\}}=y_iy_jK_{ij}(F_Q)$ and
\[
  E_A=\sum_{\substack{H\subseteq U\text{ in }\J(Q),\ A\subseteq U\setminus H\\
    |C\cap A|\text{ even for every component }C\text{ of }\Gamma(U\setminus H)}}
    2^{\kappa(U\setminus H)-1}\,y_H^2\,y_{U\setminus H}.
\]
In particular $E_A=0$ for $|A|$ odd, and $E_A$ has non-negative integer coefficients.
\end{proposition}

\begin{proof}
For fixed $H=I\cap J$, $U=I\cup J$ the product vanishes unless $A\subseteq U\setminus H$. On each
component the difference of the two indicators is a common sign $\sigma_C=\pm1$, the signs being
independent (proof of Theorem~\ref{thm:component}). Summing $\sigma_C^{|A\cap C|}$ over the two
signs gives $0$ for odd and $2$ for even exponent; the prefactor $\frac12$ completes the count.
\end{proof}

\begin{remark}[Relation to correlation inequalities]
At positive weights let $\mathbb{P}(I)=y_I/F_Q$ on $\J(Q)$ and $\varepsilon_i=\ind_{i\in I}$. Then
$\Cov(\varepsilon_i,\varepsilon_j)=y_iy_jK_{ij}(F_Q)/F_Q^2\ge0$. Non-negativity also follows from
the FKG inequality \cite{FKG}, since $y_Iy_J=y_{I\cap J}\,y_{I\cup J}$ (log-modularity; see also
\cite{AD,Holley}). We do not claim that correlation inequalities are new. What \eqref{eq:component}
adds is the explicit coefficientwise expansion, the support and strict-positivity criterion, the
exact characterization of the monomial case, and the even-boundary refinement; we make no claim
about higher cumulants.
\end{remark}

\section{Paths, reconstruction and friezes}\label{sec:paths}

\subsection{Reconstruction for paths}

\begin{theorem}[Reconstruction from the maximal interval polynomial]\label{thm:reconstruction}
Let $Q$ be any orientation of the path $1,\dots,N$ and $P=F_{[1,N]}$.
\begin{enumerate}
\item\label{it:largest} $P(1)$ is the largest entry of the coefficient-free Conway--Coxeter frieze
  of the path triangulation, and is strictly larger than $F_{[a,b]}(1)$ for every proper nonempty
  interval.
\item\label{it:recon} For every nonempty $[a,b]$ there are disjoint $S,T$ with
  $S\sqcup T=[1,N]\setminus[a,b]$ and $F_{[a,b]}=D_SZ_TP$. Hence every fixed-seed $F$-polynomial,
  including $1$, is obtained from $P$ by differentiation and zero specialization alone.
\end{enumerate}
\end{theorem}

\begin{proof}
When a source is attached to a shorter path, extending each ideal by that source is an injection
missing the empty ideal; when a sink is attached, each old ideal stays an ideal, an injection
missing the full ideal. So the number of ideals strictly increases when an interval is enlarged,
and Proposition~\ref{prop:typeA} identifies it with the frieze entry. For \ref{it:recon} remove
vertices $1,\dots,a-1$ from left to right and then $N,\dots,b+1$ from right to left; at each step
the removed vertex is a source or a sink of the current path, and Corollary~\ref{cor:single} says
that $D_i$ or $Z_i$ deletes it. Equivalently use Theorem~\ref{thm:extraction}. Finally
$D_iF_{[i,i]}=1$.
\end{proof}

The rule is as follows. To peel off the left endpoint $k$ use $D_k$ if $k\to k+1$ and $Z_k$ if
$k\leftarrow k+1$; for the right endpoint $k$ use $D_k$ if $k-1\leftarrow k$ and $Z_k$ if
$k-1\to k$.

\begin{example}[The path for $11/3$]\label{ex:path}
Take $1\to2\to3\leftarrow4\to5$ and write $y_{ijk}=y_iy_jy_k$, etc. Then
\[
  P=1+y_1+y_4+y_{12}+y_{14}+y_{45}+y_{124}+y_{145}+y_{1234}+y_{1245}+y_{12345},
\]
$P(1)=11$ and $(Z_1P)(1)=3$. For instance $D_3P=y_{124}(1+y_5)$, $D_3Z_5P=y_{124}$, while
$D_3Z_1P=0$ (inconsistent states). The fifteen interval polynomials are listed in
Table~\ref{tab:intervals}.

\begin{table}[htbp]
\caption{The interval polynomials $F_{[a,b]}$ of $1\to2\to3\leftarrow4\to5$ as extractions from
  $P=F_{[1,5]}$, with their values at $y=1$.}\label{tab:intervals}
\centering
\begin{tabular}{@{}llr@{\qquad\quad}llr@{}}
\toprule
interval & extraction & value & interval & extraction & value\\
\midrule
$[1,1]$ & $D_4Z_2Z_3Z_5P$ & 2  & $[2,5]$ & $D_1P$ & 8\\
$[1,2]$ & $D_4Z_3Z_5P$    & 3  & $[3,3]$ & $D_1D_2D_4Z_5P$ & 2\\
$[1,3]$ & $D_4Z_5P$       & 4  & $[3,4]$ & $D_1D_2Z_5P$ & 3\\
$[1,4]$ & $Z_5P$          & 7  & $[3,5]$ & $D_1D_2P$ & 5\\
$[1,5]$ & $P$             & 11 & $[4,4]$ & $D_1D_2Z_3Z_5P$ & 2\\
$[2,2]$ & $D_1D_4Z_3Z_5P$ & 2  & $[4,5]$ & $D_1D_2Z_3P$ & 3\\
$[2,3]$ & $D_1D_4Z_5P$    & 3  & $[5,5]$ & $D_1D_2D_4Z_3P$ & 2\\
$[2,4]$ & $D_1Z_5P$       & 5  & & & \\
\bottomrule
\end{tabular}
\end{table}

The associated triangulation of the octagon (vertices $0,\dots,7$ clockwise) has initial diagonals
$(0,2),(2,7),(2,6),(3,6),(3,5)$ and quiddity $(2,1,4,3,1,2,3,2)$; specialization at $y=1$ gives the
numerical frieze. The output $D_1D_4P=(1+y_2+y_{23})(1+y_5)$ (value $6$) belongs to a disconnected
convex subset and is not an individual cluster variable: arbitrary outputs of the operators need
not be cluster variables, and the operators are not mutations.

At the vertices $1,5$ the boundary data are
\[
  A=1+y_4,\quad B=y_4,\quad C=1+y_2+y_4+y_2y_4+y_2y_3y_4,\quad E=y_4(1+y_2+y_2y_3),
\]
so that $K_{15}(P)=y_2y_3y_4$ in accordance with \eqref{eq:endpoint}; at $y=1$ the first identity
of Corollary~\ref{cor:diamonds} is $11\cdot3-8\cdot4=1$.
\end{example}

\subsection{Ear deletion}
Cutting off an end triangle of a path-dual triangulation is a single extraction.

\begin{proposition}[Ear deletion]\label{prop:ear}
Let $T_0,\dots,T_N$ be the triangles of a path-dual triangulation in path order and label the
common edge of $T_{i-1},T_i$ by $i$. Delete the end triangle $T_N$ \textup{(}so diagonal $N$ becomes
a side\textup{)}, $N\ge2$. The full polynomial of the shortened strip is $F_{[1,N-1]}=D_NP$ if $N$
is a source and $Z_NP$ if $N$ is a sink; diagonals of the remaining polygon keep their polynomials,
and the largest entry of the shortened frieze is $F_{[1,N-1]}(1)$.
\end{proposition}

\begin{proof}
Only the last initial diagonal leaves the quiver; the first identity is
Corollary~\ref{cor:single}. A remaining diagonal does not cross the removed one, so its crossing
set is unchanged, and Proposition~\ref{prop:typeA} applies; the maximality follows from
Theorem~\ref{thm:reconstruction}\ref{it:largest}.
\end{proof}

For the octagon, cutting successively gives
\[
  P\xrightarrow{\;Z_5\;}P_4\xrightarrow{\;D_4\;}P_3\xrightarrow{\;Z_3\;}P_2\xrightarrow{\;Z_2\;}P_1
\]
with $P_k=F_{[1,k]}$ and values $11,7,4,3,2$. This is a precise ear-deletion description of a
successive frieze reduction; it does not claim that arbitrary curve deletions give such reductions.

\subsection{Arbitrary triangulations: the leaf-path generators}\label{subsec:leaf}
Let $\T$ be a triangulation of a convex polygon (at least four vertices, vertices listed
clockwise). Its dual graph is a tree. For a chord $\gamma$ crossing diagonals
$\tau_1,\dots,\tau_d$ in order along $\gamma$, set $\tau_k<\tau_{k+1}$ if the common corner of the
triangle between them lies on the left of the directed chord, and $\tau_{k+1}<\tau_k$ otherwise
(reversing the direction reverses both the order of labels and the left/right decision, so the
order is unchanged). Only consecutive crossings are used, even when the quiver has oriented cycles;
this is a local path poset, not the reachability order on a cyclic quiver. By the crossing-poset
formula \cite[Cor.~1.2]{PRS} (or \cite{MSW2}) the $F$-polynomial $P_\gamma$ of $\gamma$ is the
order-ideal polynomial of this path poset; it is multiaffine since $\gamma$ crosses each diagonal
at most once. If $\gamma$ is part of a longer crossed path, the two orders agree on the common
consecutive segment.

Let $\iota(G)=y_VG(y^{-1})$ on multiaffine polynomials. Then $\iota^2=\mathrm{id}$,
$\iota(F_Q)=F_{Q^{\op}}$, $\iota Z_i\iota=y_iD_i$ and $\iota D_i\iota=y_iZ_i$.

\begin{proposition}[Minimal leaf-path generating family]\label{prop:leafpath}
Let the dual tree of $\T$ have $\ell$ leaves. For each unordered pair of leaves take the chord
joining the two ear tips. The resulting $\binom{\ell}{2}$ polynomials generate every fixed-seed
$F$-polynomial by the $D_i,Z_i$ \textup{(}hence also if $\iota$ is allowed\textup{)}. Every family
of individual seed $F$-polynomials generating all others under $D_i,Z_i,\iota$ contains each of
them. So the smallest generating family has exactly $\binom{\ell}{2}$ members, and it has one member
if and only if the dual tree is a path.
\end{proposition}

\begin{proof}
The triangles met by a chord form a simple path in the dual tree. Extend it at both ends to a
leaf-to-leaf path. The chord between the ear tips of two leaves crosses exactly the diagonals on
the tree path between them, and the crossing sequence of the original chord is a consecutive
subpath. The corresponding poset is convex, labels and orientations agree, so
Theorem~\ref{thm:extraction} extracts the polynomial without a monomial factor. The initial
polynomials $1$ are obtained by fixing all variables.

For necessity call a variable \emph{essential} for a multiaffine polynomial if both exponents $0$
and $1$ occur among its monomials. An order-ideal polynomial has exactly its vertex variables
essential. $D_i$ and $Z_i$ select subsets of monomials, and $\iota$ complements exponents, so none
of them can create new essential variables; hence the essential support of an output is contained in
that of its input. The leaf-path polynomial has as essential support the whole edge set of the tree
path. A chord with crossing set containing this must start and end at the two ear tips (the only
vertices opposite the first and last diagonal), so it is the leaf-path chord itself. Distinct leaf
pairs give incomparable supports. A tree with at least two vertices has exactly two leaves if and
only if it is a path.
\end{proof}

The generators are maximal in crossing support, not necessarily in numerical value. For the
central-triangle triangulation of the hexagon, $\ell=3$ and the six non-initial polynomials are
$1+y_i$ and $1+y_i+y_iy_{i+1}$ (indices mod $3$); the three two-variable polynomials are all
necessary, so one maximal numerical entry cannot suffice.

\section{Specialization to \texorpdfstring{$q$}{q}-rationals and \texorpdfstring{$q$}{q}-friezes}
\label{sec:q}

Put $[m]_q=1+q+\dots+q^{m-1}$ and recall $\ev_qF=F(q,\dots,q)$, so that
$\ev_qF_Q=\sum_{I\in\J(Q)}q^{|I|}$ is the rank generating polynomial of $\J(Q)$. A closure in the
sense of \cite[Def.~3.4]{MGO} is a forward-closed vertex set; for $G=Q^{\op}$, its $\ell$-vertex
closures are exactly the ideals of $Q$ of size $\ell$. So $F_Q$ is a multivariate refinement of the
closure count.

Let $r/s>1$ be reduced with even regular continued fraction $[a_1,\dots,a_{2m}]$, and let
$N=\sum_ha_h-1$. As in \cite[Def.~3.1]{MGO}, orient successive blocks of edges to the left, right,
left, \dots\ with lengths $a_1-1,a_2,\dots,a_{2m-1},a_{2m}-1$ (for $m=1$: $a_1-1$, $a_2-1$), call
the path $G_{r/s}$, and set $Q=G_{r/s}^{\op}$, $P=F_{[1,N]}$. Write $[r/s]_q=R(q)/S(q)$ with
$R(0)=S(0)=1$. By \cite[Thm.~4, Cor.~B.4]{MGO},
\begin{equation}\label{eq:RS}
  R(q)=\ev_qP,\qquad S(q)=\ev_qF_{[a_1+1,N]}.
\end{equation}

\begin{corollary}[Extraction of a $q$-rational]\label{cor:qrational}
$S(q)=\ev_q(Z_1P)$ and $[r/s]_q=\ev_qP/\ev_q(Z_1P)$. Equivalently the denominator is the
specialization of $D_{\{1,\dots,a_1-1\}}Z_{a_1}P$. All interval rank polynomials are of the form
$\ev_q(D_SZ_TP)$.
\end{corollary}

\begin{proof}
In $Q$ the initial block of $a_1-1$ arrows points right and the next arrow (if any) points left, so
$\up1=[1,a_1]$ and $Z_1P=F_{[a_1+1,N]}$ by Corollary~\ref{cor:single}. The operator formula follows
by peeling the first $a_1-1$ sources and then the leftmost sink (or the sole remaining vertex).
\end{proof}

This recovers the known $q$-rational. What is new is the independent coefficient variables and the
operators acting on them; note that $\frac{d}{dq}\ev_qF=\sum_i\ev_q(D_iF)$, so differentiating the
one-variable polynomial does not retain an individual vertex operation.

\subsection{\texorpdfstring{$q$}{q}-continuants and the frieze diamond}
For positive integers $c_h$ let $C^q_{i,j}$ be the $q$-continuant of $(c_{i+1},\dots,c_{j-1})$: the
determinant with diagonal $[c_h]_q$, superdiagonal $q^{c_h-1}$ in row $h$ and subdiagonal $1$;
$C^q_{i,i}=0$, $C^q_{i,i+1}=1$. With
\[
  M_q(c)=\begin{pmatrix}[c]_q&-q^{c-1}\\1&0\end{pmatrix},\qquad \det M_q(c)=q^{c-1},
\]
these give the negative $q$-continued fractions of \cite{MGO}. The $q$-Euler identity
\cite[Prop.~5.5]{MGO} reads
\begin{equation}\label{eq:euler}
  C^q_{i,k}C^q_{j,l}-C^q_{j,k}C^q_{i,l}
  =q^{\sum_{h=j}^{k-1}(c_h-1)}\,C^q_{i,j}C^q_{k,l}\qquad(i<j<k<l).
\end{equation}
For $F=F_{[a,b]}$, $a<b$, Corollaries~\ref{cor:endpoint} and~\ref{cor:diamonds} give
\begin{align}
  \ev_q(F\,D_aD_bF-D_aF\,D_bF)&=q^{b-a-1}, & \ev_q(D_bF\,Z_aF-F\,Z_aD_bF)&=q^{b-a},\\
  \ev_q(D_aF\,Z_bF-F\,D_aZ_bF)&=q^{b-a}, & \ev_q(F\,Z_aZ_bF-Z_aF\,Z_bF)&=q^{b-a+1}.
\end{align}
In a boundary matrix the monomial records the internal vertices; in a $q$-continuant it records the
integers $c_h-1$. The four boundary-state diamonds need not be four adjacent entries of the
continuant array: forced monomials and normalization must be taken into account.

\begin{example}[The $q$-frieze for $11/3$]
For the path of Example~\ref{ex:path}, $11/3=[3,1,1,1]$, with negative continued fraction
$[[4,3]]=4-\frac13$, and
\[
  R(q)=1+2q+3q^2+2q^3+2q^4+q^5,\qquad S(q)=1+q+q^2,
\]
in agreement with $[11/3]_q=[4]_q-q^3/[3]_q$. Moreover $D_5P=y_4F_{[1,3]}$, $Z_1D_5P=y_4$,
$Z_1P=F_{[4,5]}$, and the second identity of Corollary~\ref{cor:diamonds}, after cancelling $y_4$,
reads
\[
  F_{[1,3]}F_{[4,5]}-P=y_1y_2y_3,
\]
with $F_{[1,3]}=1+y_1+y_{12}+y_{123}$, $F_{[4,5]}=1+y_4+y_{45}$. Under uniform specialization this
is the $q$-continuant diamond $[4]_q[3]_q-R(q)=q^3$, i.e.\ \eqref{eq:euler} for the vertices
$1,2,3,4$ of the octagon (interior quiddities $4,3$). Thus boundary extraction gives an
independent-variable lift of the $q$-frieze relation, not only of its value at $q=1$.
\end{example}

\subsection{Normalization and the full \texorpdfstring{$q$}{q}-frieze}
For nonzero $f\in\Z[q]$ let $\nu_q(f)$ be its lowest exponent and $\nor(f)=q^{-\nu_q(f)}f$. A power
of $q$ may occur even at an initial diagonal of a continuant frieze: in the octagon,
$C^q_{2,7}=q^3$, although $(2,7)$ is an initial diagonal with $F$-polynomial $1$. Use the clockwise
polygon convention: following the chord from $i$ to $j$, a shared corner on the clockwise boundary
arc from $i$ to $j$ lies to the left and gives an increasing arrow.

\begin{theorem}[Normalized $q$-frieze reconstruction]\label{thm:qfrieze}
Let $\T$ be any triangulation of a convex polygon with quiddity $(c_h)$ and let $\gamma=(i,j)$ be a
chord that is not a side, with crossing-poset polynomial $P_\gamma$. Then
\begin{equation}\label{eq:nor}
  \nor(C^q_{i,j})=\ev_qP_\gamma,
\end{equation}
where the continuant is taken over the interior vertices of the clockwise arc from $i$ to $j$. For
an initial diagonal both sides equal $1$. If $\T$ has a path dual graph and $\gamma$ crosses
$[a,b]$, this reads $\nor(C^q_{i,j})=\ev_qF_{[a,b]}=\ev_q(D_SZ_TP)$ with $S,T$ as in
Theorem~\ref{thm:reconstruction}; in general $P_\gamma$ is extracted from a leaf-path generator
\textup{(}Proposition~\ref{prop:leafpath}\textup{)}.
\end{theorem}

\begin{proof}
\emph{Step 1: ear deletion preserves $\nor(C^q_{i,j})$.} Let an ear with tip $w$ be removed,
$w\notin\{i,j\}$. If $w$ lies on the arc, the quiddity triple $(u,1,v)$ is replaced by $(u-1,v-1)$,
and
\[
  M_q(u)M_q(1)M_q(v)=q\,M_q(u-1)M_q(v-1)
\]
by direct multiplication (the entries are $q[u-1]_q[v-1]_q-q^{u-1}$, $-q^{v-1}[u-1]_q$, $q[v-1]_q$,
$-q^{v-1}$). Since a continuant is the upper-left entry of the product of the $M_q$, this
multiplies the continuant by $q$. If $w$ is first or last among the interior arc vertices, the
corresponding boundary identities (the first row of $M_q(1)M_q(v)$ equals $q$ times that of
$M_q(v-1)$; the first column of $M_q(u)M_q(1)$ equals that of $M_q(u-1)$) give the same conclusion,
and if $w$ is the only interior arc vertex the continuant is $[1]_q=1$. An ear off the arc does not
change interior arc quiddities.

\emph{Step 2: reduction to a strip.} For a chord with non-empty crossing sequence, remove ears off
the traversed strip. The chord endpoints are never removed, since a chord leaving an ear tip would
cross the separating edge. The remaining triangulation is a strip whose two ear tips are the chord
endpoints; its interior arc quiddities $c'_1,\dots,c'_k$ are all $\ge2$.

\emph{Step 3: the strip.} The path poset of the strip consists of $k$ blocks of $c'_h-1$ vertices,
each block an increasing chain (the internal crossed diagonals at one arc vertex occur
consecutively), consecutive blocks joined by one decreasing arrow (the triangle containing the
boundary side between consecutive arc vertices has its common corner on the other arc). Let $P_h$
be the rank polynomial after $h$ blocks; $P_0=1$, $P_1=[c'_1]_q$. The new chain of $c'_h-1$
vertices is attached by a decreasing arrow: when the previous last vertex $u$ is unoccupied any
ideal of the new chain is allowed; when $u$ is occupied the new first vertex is forced. The pairs
lost relative to $[c'_h]_qP_{h-1}$ are those with $u$ occupied and the new chain empty. In the old
chain, $u$ occupied means the whole block is occupied, with earlier choices unrestricted. Hence
\[
  P_h=[c'_h]_qP_{h-1}-q^{c'_{h-1}-1}P_{h-2}\qquad(h\ge2),
\]
the tridiagonal $q$-continuant recurrence, and all these polynomials have constant term $1$.
Combining Steps 1--3 proves \eqref{eq:nor}.

\emph{Initial diagonals and sides.} Remove ears from both sides of an initial diagonal until a
single triangle with it as a side remains; for a side, the short arc has value $1$ and ear removal
reduces the long arc to the triangle case. All these normalize to $1$. The final statement is
Theorem~\ref{thm:reconstruction} and Proposition~\ref{prop:leafpath}.
\end{proof}

Hence $\nu_q(C^q_{i,j})$ must be restored to recover the unnormalized continuant frieze;
\eqref{eq:nor} is an equality of normalized entries.

\subsection{Relation to \texorpdfstring{$\SL_2(\Z)$}{SL2(Z)}-tilings}
Morier-Genoud--Ovsienko--Tabachnikov \cite{MGOT} relate positive integral friezes to Farey polygons
and classify doubly antiperiodic $\SL_2$-tilings with a positive fundamental rectangle. Put
$v_0=(1,0)^t$, $v_1=(0,1)^t$, $v_{j+1}=[c_j]_qv_j-q^{c_{j-1}-1}v_{j-1}$ and
$w_i=\det(v_i,v_{i+1})$. Over $\Q(q)$, $w_i=\prod_{0\le h<i}q^{c_h-1}$ and
$\Delta_{ij}:=\det(v_i,v_j)=w_iC^q_{i,j}$ ($i<j$). The matrix $(\Delta_{ij})$ has rank $\le2$, and
the Pl\"ucker identity gives
$\Delta_{i,j}\Delta_{i+1,j+1}-\Delta_{i,j+1}\Delta_{i+1,j}=w_iw_j$ for $i+1<j$, a rank-two array
with monomial local minors. This does not classify $q$-deformed tilings; periodicity, normalization
and positivity conditions would have to be treated separately.

\section{Alternating sign matrices and their order-ideal polynomials}\label{sec:asm}

An alternating sign matrix (ASM) of order $n$ is an $n\times n$ matrix over $\{0,1,-1\}$ whose rows
and columns have alternating non-zero entries, beginning and ending with $1$; $\ASM_n$ is the set of
these. For $B\in\ASM_n$ the column sums of the first $r$ rows are $0$ or $1$ with exactly $r$ ones,
at positions $t_{r,1}<\dots<t_{r,r}$. These rows form a \emph{monotone triangle}:
$t_{r+1,j}\le t_{r,j}\le t_{r+1,j+1}$, $t_{n,j}=j$. The ASM is recovered by differencing consecutive
rows.

\begin{definition}\label{def:Pi}
Every monotone triangle has $j\le t_{r,j}\le j+n-r$. Let
\[
  \Pi_n=\{(r,j,k):1\le j\le r<n,\ j<k\le j+n-r\},
\]
the occupancy of $(r,j,k)$ meaning $t_{r,j}\ge k$, with order generated by the implications
\begin{align*}
  (r,j,k)&\Rightarrow(r,j,k-1), & (r,j,k)&\Rightarrow(r,j+1,k+1),\\
  (r+1,j,k)&\Rightarrow(r,j,k), & (r,j,k)&\Rightarrow(r+1,j+1,k)
\end{align*}
(only between actual vertices; the others are the fixed true or false conditions given by the
bounds). An implication $v\Rightarrow u$ means $u\le v$.
\end{definition}

\begin{proposition}[Threshold realization; cf.\ \cite{Striker}]\label{prop:threshold}
$\ASM_n\leftrightarrow\J(\Pi_n)$ bijectively, and $|\Pi_n|=\binom{n+1}{3}$.
\end{proposition}

\begin{proof}
Along the implications $j$ is non-decreasing; for constant $j$, $r$ is non-increasing; for constant
$j,r$, $k$ strictly decreases. So there is no directed cycle. The threshold set of a monotone
triangle is an ideal. Conversely, for an ideal $I$ put $t_{r,j}=j+\#\{k:(r,j,k)\in I\}$ and add the
bottom row $(1,\dots,n)$. The first implication makes occupied thresholds an initial segment; the
other three encode $t_{r,j}+1\le t_{r,j+1}$, $t_{r+1,j}\le t_{r,j}$, $t_{r,j}\le t_{r+1,j+1}$ (an
inequality $s\le t$ is equivalent to $s\ge k\Rightarrow t\ge k$ for all $k$). The count is
$\sum_{r=1}^{n-1}r(n-r)=\binom{n+1}{3}$.
\end{proof}

\begin{definition}
$A_n(y)=F_{\Pi_n}(y)=\sum_{I\in\J(\Pi_n)}y_I$; thus $A_n(1)=\bigabs{\ASM_n}$ and $A_n(q,\dots,q)$ is the
rank generating polynomial of $\J(\Pi_n)$. Direct enumeration gives $A_n(1)=2,7,42,429$ for
$n=2,\dots,5$.
\end{definition}

\subsection{Extraction}
Proposition~\ref{prop:deletion} and Theorem~\ref{thm:extraction} apply to $\Pi_n$. They have the
following ASM meaning: for disjoint sets $S,T$ of thresholds, $D_SZ_TA_n$, which equals
$y_{L\setminus S}F_R$ or $0$, is the generating polynomial of those ASMs (monotone triangles)
satisfying the prescribed events ``$t_{r,j}\ge k$'' for $(r,j,k)\in S$ and ``$t_{r,j}<k$'' for
$(r,j,k)\in T$, with the weight of $S$ removed.

\begin{corollary}\label{cor:asmextraction}
If $R\subseteq\Pi_n$ is order-convex then $F_R=D_SZ_TA_n$ for suitable $S,T$; in particular the
number of ASMs of order $n$ satisfying the corresponding threshold conditions equals $F_R(1)$. If
the Hasse diagram of $R$ is an oriented path, all type $A$ interval $F$-polynomials of that path are
obtained. For two threshold vertices, $K_{ij}(A_n)$ is given by \eqref{eq:component}.
\end{corollary}

\subsection{Tetrahedral coordinates and convex embeddings of paths}
Put $(a,b,c,d)=(j-1,\,r-j,\,k-j-1,\,n-r-k+j)$ and $m=n-2$. Then $\Pi_n$ is the set of non-negative
integer quadruples of sum $m$; the generating downward moves are exactly the transfers of one unit
from $b$ or $c$ to $a$ or $d$. Consequently, for $x=(a,b,c,d)$ and $x'=(a',b',c',d')$,
\begin{equation}\label{eq:tetra}
  x\le x'\iff a\ge a',\ d\ge d',\ b\le b',\ c\le c'.
\end{equation}
(One implication follows from the transfers; the converse by moving units from coordinates in excess
to those in deficit.) The rank function is $b+c\in\{0,\dots,m\}$. The map
$(a,b,c,d)\mapsto(b,a,d,c)$ is an order-reversing involution of $\Pi_n$ by \eqref{eq:tetra}.

Let the oriented path with $N$ vertices have word $\sigma=(\sigma_1,\dots,\sigma_{N-1})$,
$\sigma_t=+$ for an increasing edge, and let $-\sigma$ be the word with all signs reversed. For
$0\le t\le N-1$ let $p_t,d_t$ be the numbers of $+$ and $-$ among the first $t$ signs, $p=p_{N-1}$,
and
\[
  M(\sigma)=\max_{0\le t<N}(d_t+p-p_t).
\]

\begin{theorem}[Universal convex path embedding]\label{thm:embedding}
The path poset with word $\sigma$ embeds order-convexly into $\Pi_n$ whenever
\[
  n\ge2+\min\{M(\sigma),M(-\sigma)\}.
\]
In particular $n\ge N+1$ suffices for every orientation, and this uniform bound is optimal: the
chain of $N$ vertices needs $n\ge N+1$.
\end{theorem}

\begin{proof}
Let $m\ge M(\sigma)$ and put, with third coordinate $c=0$,
\begin{equation}\label{eq:embed}
  v_t=(d_t,\ m-d_t-p+p_t,\ 0,\ p-p_t),\qquad0\le t<N.
\end{equation}
All coordinates are non-negative and sum to $m$. A $+$ step transfers a unit from $d$ to $b$, a $-$
step from $b$ to $a$; by \eqref{eq:tetra} these are covers in the intended directions. As $t$ grows
$a$ is non-decreasing and $d$ non-increasing. If both signs occur between $s<t$, both inequalities
are strict, so by \eqref{eq:tetra} neither $v_s\le v_t$ nor $v_t\le v_s$. If only one sign occurs,
$v_s$ and $v_t$ differ in exactly the two coordinates of one transfer type, and every element of
their order interval is one of the consecutive $v_u$ (the other two coordinates are fixed). So the
induced order is that of the word and the image is order-convex.

If instead $m\ge M(-\sigma)$, apply the construction to $-\sigma$ and compose with the
order-reversing involution above (which preserves convexity). Since $M(\sigma)\le N-1$, $m\ge N-1$
always works. Any chain in $\Pi_n$ has at most $m+1=n-1$ elements, so the all-increasing path needs
$N\le n-1$.
\end{proof}

\begin{corollary}[All oriented path polynomials from ASMs]\label{cor:allpaths}
For every oriented $A_N$ path there are disjoint sets $S,T$ of thresholds of $\Pi_{N+1}$ such that,
after identifying variables with the embedded thresholds, $F_{[1,N]}=D_SZ_TA_{N+1}$; all interval
$F$-polynomials of the path follow. In particular, for every rational $r/s>1$ with even continued
fraction $[a_1,\dots,a_{2m}]$ the $q$-rational $[r/s]_q$ is the ratio of two specializations of
threshold extractions from an ASM polynomial: first extract $P$, then $Z_1P$
\textup{(}Corollary~\ref{cor:qrational}\textup{)}. Moreover, the numerator $R(1)$ counts the ASMs of
order $N+1$ satisfying the corresponding corner-sum conditions.
\end{corollary}

\begin{proof}
For the convex image $R$ take $S=\dn R\setminus R$, $T=\Pi_{N+1}\setminus\dn R$
(Theorem~\ref{thm:extraction}), and use Theorem~\ref{thm:reconstruction} and
Corollary~\ref{cor:qrational}.
\end{proof}

\begin{remark}[What is, and is not, ASM-specific]
Theorem~\ref{thm:embedding} is a statement about the tetrahedral poset $\Pi_n$ alone; its proof uses
only the description \eqref{eq:tetra} of the order and no property of ASMs. What is ASM-specific is
the interpretation (Corollary~\ref{cor:asmextraction}): the extracted polynomials count ASMs under
prescribed corner-sum events, with the corner-sum meaning of the variables given in
Section~\ref{sec:lambda}. We do not know a meaning for the independent threshold weights in ASM
enumeration.
\end{remark}

\subsection{Sharpness of the bound, exact values for \texorpdfstring{$N\le7$}{N <= 7}}
\label{subsec:sharp}
The bound of Theorem~\ref{thm:embedding} is only sufficient. Let $\nmin(\sigma)$ be the smallest $n$
for which $\Pi_n$ contains an order-convex copy of the path with word $\sigma$, and put
$n_\sigma=2+\min\{M(\sigma),M(-\sigma)\}$. Because convexity forces consecutive vertices to be
covers, $\nmin$ can be found by exhaustive search along sequences of covers. We carried this out for
all orientations with $2\le N\le7$ ($126$ words; details in Appendix~\ref{app:search}). The results
are as follows.
\begin{itemize}
\item The bound $n_\sigma$ equals $\nmin$ for all orientations with $N\le4$, and for $98$ of the
  $126$ orientations with $N\le7$.
\item Among the other $28$, $n_\sigma-\nmin=1$ except for the two words \word{+--++-} and
  \word{-++--+} ($N=7$), where it is $2$.
\item The first loose cases are \word{+--+} and \word{-++-} ($N=5$), embeddable in $\Pi_4$ although
  $n_\sigma=5$; they use both coordinates $b,c$, not only the slice $c=0$.
\end{itemize}
For alternating words $(+,-,+,-,\dots)$ with $2h$ edges one has $M=h$, so $\Pi_{h+2}$ contains a
convex alternating path with $2h+1$ vertices.

\begin{question}\label{q:nmin}
Find the exact value of $\nmin(\sigma)$ in terms of $\sigma$ (the loose cases suggest a construction
using both coordinates $b$ and $c$), and classify all convex induced paths in $\Pi_n$.
\end{question}

\begin{example}[A five-vertex fence in order four]
Let $n=4$, $m=2$, $\sigma=(+,-,+,-)$. Formula~\eqref{eq:embed} gives, in $(r,j,k)$ coordinates,
$(1,1,2),(2,1,2),(2,2,3),(3,2,3),(3,3,4)$. The excluded thresholds are
$T=\{(1,1,3),(1,1,4),(2,1,3),(3,1,2),(2,2,4)\}$, and
$Z_TA_4=F_{1\to2\leftarrow3\to4\leftarrow5}$ with rank polynomial
\[
  1+3q+3q^2+3q^3+2q^4+q^5\qquad(\text{value }13),
\]
whereas
\[
  A_4(q,\dots,q)=1+3q+3q^2+5q^3+6q^4+6q^5+6q^6+5q^7+3q^8+3q^9+q^{10}\qquad(\text{value }42).
\]
At the endpoints $i=(1,1,2)$, $j=(3,3,4)$ the ambient boundary determinant specializes to
\[
  4q^3+6q^4+7q^5+7q^6+6q^7+4q^8+q^9\qquad(\text{value }35),
\]
while that of the extracted fence is exactly the product of its three internal variables,
specializing to $q^3$. (These numbers were reproduced by direct enumeration of the ten quadruples of
sum two and their down-sets.)
\end{example}

\begin{example}[The minimal ASM order for $11/3$]
For the orientation $(+,+,-,+)$ of Example~\ref{ex:path}, $M(\sigma)=M(-\sigma)=3$ and
\eqref{eq:embed} at $n=5$ gives
\[
  R=\{(1,1,2),(2,1,2),(3,1,2),(3,2,3),(4,2,3)\},
\]
identified with $y_1,\dots,y_5$. The forced sets are
\begin{align*}
  S&=\{(2,2,3),(3,3,4),(4,3,4),(4,4,5)\},\\
  T&=\{(1,1,3),(1,1,4),(1,1,5),(2,1,3),(2,1,4),(2,2,4),\\
   &\phantom{{}=\{}(2,2,5),(3,1,3),(3,2,4),(3,3,5),(4,1,2)\},
\end{align*}
with $S=\dn R\setminus R$, $T=\Pi_5\setminus\dn R$. Then $D_SZ_TA_5=P$ is the full $11/3$ polynomial
and
\[
  [11/3]_q=\frac{\ev_q(D_SZ_TA_5)}{\ev_q(Z_1D_SZ_TA_5)}.
\]
Here five free thresholds sit in a $20$-element poset. Order five is minimal: for $n\le3$ there is
no chain of three elements. For $n=4$ the rank function takes the values $0,1,2$; the first three
path vertices form a saturated chain, hence have ranks $0,1,2$, and then the last two have ranks
$1,2$; but by \eqref{eq:tetra} every rank-$0$ vertex of $\Pi_4$ lies below every rank-$2$ vertex,
making the first and fifth vertices comparable, contradicting the mixed-sign order. (Exhaustive
search confirms this: $\Pi_4$ has $4$ induced copies of this path but none is convex.)
\end{example}

\begin{example}[Order three]
For $n=3$ write the monotone triangle as
\[
  \begin{array}{@{}c@{\;}c@{\;}c@{\;}c@{\;}c@{}}
    &&z&&\\ &p&&q'&\\ 1&&2&&3
  \end{array}
\]
and let $a,b,c,d$ be the variables of the thresholds $z\ge2$, $q'\ge3$, $z\ge3$, $p\ge2$. Both $c,d$
require $a,b$, with no other relations; $\J(\Pi_3)$ has the $7$ elements
$\emptyset,a,b,ab,abc,abd,abcd$ and
\begin{equation}
  G:=A_3(a,b,c,d)=1+a+b+ab(1+c)(1+d),\qquad G(q,q,q,q)=1+2q+q^2+2q^3+q^4.
\end{equation}
Extractions: $Z_cG=1+a+b+ab+abd=F_{a\to d\leftarrow b}$, $D_cG=ab(1+d)$, $D_aZ_cG=1+b+bd$,
$D_cZ_aG=0$, $D_cD_dG=ab$. The boundary determinants are
\begin{equation}
  K_{ab}(G)=c+d+cd,\qquad K_{cd}(G)=ab(1+a+b),\qquad K_{ac}(G)=b(1+b)(1+d).
\end{equation}
For the first: $A=B=C=1$, $E=(1+c)(1+d)$, and in \eqref{eq:component} the only possible $H$ is empty,
with the three connecting differences $\{a,b,c\},\{a,b,d\},\{a,b,c,d\}$ contributing $c,d,cd$. At
weights $1$: $7\cdot4-5\cdot5=3$, versus $11\cdot3-8\cdot4=1$ for the path of
Example~\ref{ex:path}; deleting $c$ leaves one connecting region and $K_{ab}(Z_cG)=d$, the monomial
for the path $a\to d\leftarrow b$. Under uniform specialization the two determinants are $2q+q^2$
and $q$.
\end{example}

\section{The \texorpdfstring{$\lambda$}{lambda}-determinant and corner sums}\label{sec:lambda}

For an $n\times n$ matrix $M$ let $M_i^j$ be the submatrix with row $i$ and column $j$ deleted, and
let $M_{1,n}^{1,n}$ be the submatrix with the first and last rows and columns deleted. The
Desnanot--Jacobi identity is
$\det M\,\det M_{1,n}^{1,n}=\det M_1^1\det M_n^n-\det M_1^n\det M_n^1$. Robbins and Rumsey
\cite{RR} replaced the minus sign by $\lambda$:
\begin{equation}\label{eq:lambda}
  \bigabs{M}_\lambda\bigabs{M_{1,n}^{1,n}}_\lambda
  =\bigabs{M_1^1}_\lambda\bigabs{M_n^n}_\lambda
  +\lambda\bigabs{M_1^n}_\lambda\bigabs{M_n^1}_\lambda,
\end{equation}
over the rational-function field in generic entries; the empty determinant is $1$ and
$\bigabs{M}_\lambda$ is the entry for $n=1$. At $\lambda=-1$ it is $\det M$. Their expansion is
\begin{equation}\label{eq:RR}
  \bigabs{M}_\lambda=\sum_{B\in\ASM_n}\lambda^{\inv(B)-\nu(B)}(1+\lambda)^{\nu(B)}
  \prod_{i,j}m_{ij}^{b_{ij}},
\end{equation}
with $\nu(B)=\#\{(i,j):b_{ij}=-1\}$ and $\inv(B)=\sum_{i<k,\,j>\ell}b_{ij}b_{k\ell}$. For the generic
$3\times3$ matrix $M$ with rows $(a,b,c)$, $(d,e,f)$, $(g,h,i)$,
\[
  \bigabs{M}_\lambda=aei+\lambda(bdi+afh)+\lambda^2(bfg+cdh)+\lambda^3ceg
  +\lambda(1+\lambda)\,bdfh/e;
\]
for the all-ones matrix it is $(1+\lambda)^3$, and at $\lambda=1$ it equals $8$, not $7$, because
the non-permutation ASM has weight $2$.

\subsection{Corner sums}
For $B=(b_{uv})\in\ASM_n$ let $C_{r,s}(B)=\sum_{u\le r,\,v\le s}b_{uv}$. The threshold $(r,j,k)$ is
occupied if and only if $C_{r,k-1}\le j-1$ (since $C_{r,s}$ counts the entries of row $r$ of the
monotone triangle that are $\le s$). So every threshold variable records a corner-sum event of the
original ASM. If all variables at $(r,j,s+1)$ are specialized to $z_{r,s}$ independently of $j$,
their combined exponent is $h_{r,s}(B)=\min(r,s)-C_{r,s}(B)$, and
\begin{equation}\label{eq:corner}
  A_n\big|_{y_{r,j,s+1}=z_{r,s}}=\sum_{B\in\ASM_n}\ \prod_{1\le r,s<n}z_{r,s}^{h_{r,s}(B)}.
\end{equation}
Writing $I(B)$ for the ideal of $B$, the rank is
$\rho(B)=|I(B)|=\sum_{r,s}h_{r,s}(B)=\sum_uu^2-\sum_{u,v}uv\,b_{uv}$; for permutation matrices
$\rho(B_\pi)=\frac12\sum_u(u-\pi(u))^2$. It does not record the inversion number: the transposition
$(1,3)$ has $\rho=4$, $\inv=3$, while $231$ has $\rho=3$, $\inv=2$. The corner-sum matrix, and its
description of ASMs by monotone triangles/height functions, are classical \cite{RR,MRR,Bressoud};
the point here is only that they are the threshold variables of $\Pi_n$.

\subsection{Local interlacing statistics}
For a monotone triangle and $r<n$, relative to the entries $L=t_{r+1,j}$, $R=t_{r+1,j+1}$ beneath it,
position $(r,j)$ is \emph{left} if $t_{r,j}=L$, \emph{right} if $t_{r,j}=R$, and \emph{special} if
$L<t_{r,j}<R$. Let $\Rst(B)$, $\Sst(B)$ count right and special positions. (These are the classical
statistics in the Robbins--Rumsey/Mills--Robbins--Rumsey approach \cite{RR,MRR,Bressoud}.)

\begin{lemma}\label{lem:stats}
For $B\in\ASM_n$: $\nu(B)=\Sst(B)$ and $\inv(B)-\nu(B)=\Rst(B)$.
\end{lemma}

\begin{proof}
Write $E_r$ for the occupied columns after $r$ rows, so
$b_{r,s}=\ind_{s\in E_r}-\ind_{s\in E_{r-1}}$. Every $-1$ occurs at a member of
$E_{r-1}\setminus E_r$, which by interlacing is exactly a special position of row $r-1$. For
inversions sum first over earlier rows:
\[
  \inv(B)=\sum_{r=2}^n\sum_{x\in E_{r-1}}
  \bigl(\#\{s\in E_r:s<x\}-\#\{s\in E_{r-1}:s<x\}\bigr).
\]
At $x=t_{r-1,j}$ the second count is $j-1$; the first is $j-1$ if $x=t_{r,j}$ and $j$ otherwise, by
interlacing and strict row increase. So every right or special position contributes one inversion and
every left position none.
\end{proof}

Define $H_n(y;u,v)=\sum_{B\in\ASM_n}u^{\Rst(B)}v^{\Sst(B)}y_{I(B)}$. It refines $A_n$:
$H_n(y;1,1)=A_n(y)$. It is a coefficient reweighting of the monomials of $A_n$ (the
left/right/special type of each position is determined by the occupied thresholds), not a
substitution of independent variables, and it is \emph{not} an order-ideal polynomial.

\begin{theorem}[$\lambda$-determinant in corner-sum form]\label{thm:lambda}
For $M=(m_{rs})$ with invertible entries put
\[
  \theta_{r,s}=\frac{m_{r,s+1}m_{r+1,s}}{m_{r,s}m_{r+1,s+1}}\qquad(1\le r,s<n).
\]
Then
\begin{equation}\label{eq:lambdacorner}
  \bigabs{M}_\lambda=\Bigl(\prod_{r=1}^nm_{rr}\Bigr)\,
  H_n(y;\lambda,1+\lambda)\Big|_{y_{r,j,s+1}=\theta_{r,s}}.
\end{equation}
In particular, for $M(q)=(q^{-rs})$ and $A=\sum_{r=1}^nr^2$ one has
$q^A\bigabs{M(q)}_\lambda=H_n(q,\dots,q;\lambda,1+\lambda)$.
\end{theorem}

\begin{proof}
The mixed difference $b_{rs}=C_{r,s}-C_{r-1,s}-C_{r,s-1}+C_{r-1,s-1}$ and the fact that $C$ has the
same boundary values for all ASMs give
\[
  \prod_{r,s}m_{rs}^{b_{rs}}=\Bigl(\prod_rm_{rr}\Bigr)\prod_{r,s<n}\theta_{r,s}^{\min(r,s)-C_{r,s}}
\]
(compare the exponent of each $m_{rs}$; the term $\min(r,s)$ corresponds to the identity matrix). By
\eqref{eq:corner} the exponents are the grouped threshold specialization, and Lemma~\ref{lem:stats}
identifies the weights with those of \eqref{eq:RR}. For $M(q)$ all $\theta_{r,s}=q$ and the diagonal
product is $q^{-A}$.
\end{proof}

\begin{remark}[What this does and does not show]
Theorem~\ref{thm:lambda} is an exact comparison of the two ASM-indexed weight systems, but it is a
reparametrization: $\prod m_{rs}^{b_{rs}}$ is rewritten through the height function. It collapses the
$\binom{n+1}{3}$ independent thresholds to the $(n-1)^2$ variables $\theta_{r,s}$ and uses weights
$(u,v)=(\lambda,1+\lambda)$ that are not order-ideal weights. Hence the extraction operators and the
component expansion of Sections~\ref{sec:extraction} and~\ref{sec:boundary} do not apply to $H_n$ (a
corresponding theorem for reweighted $H_n$ is not claimed). In order three the unique special
triangle $(z,p,q')=(2,1,3)$ has rank $2$, so its term in $H_3(q,\dots,q;\lambda,1+\lambda)$ is
$\lambda(1+\lambda)q^2$; at $(u,v)=(1,1)$ the seven ASMs have unit weight, at $(1,2)$ one gets $8$ at
$q=1$. The point $(1,1)$ does not lie on the curve $(u,v)=(\lambda,1+\lambda)$, so $A_n$ does not
arise from \eqref{eq:lambdacorner} for any value of $\lambda$. At order two,
$\bigabs{\B_{ij}(F)}_\lambda=K_{ij}(F)+(1+\lambda)BC$.
\end{remark}

The octahedron recurrence and its matching models \cite{Speyer,DF} provide further determinant-type
settings; a recurrence in the independent threshold variables has not been established.

\section{Concluding remarks and open questions}

Order-convex subposets are exactly what the operators $D_i,Z_i$ can extract from $F_Q$, and the
endpoint determinant of a path, a single monomial, becomes a connected-component generating
polynomial with non-negative coefficients for an arbitrary poset; the monomial case is characterized
by Corollary~\ref{cor:monomial}. For polygon triangulations the leaf-to-leaf chord polynomials
measure exactly the obstruction to one-polynomial reconstruction, and normalized $q$-frieze entries
are $q$-specializations of extractions. For ASMs, every oriented path occurs as a convex slice of
$\Pi_n$, $n\ge N+1$.

We close with some questions.
\begin{enumerate}[label=\textup{(\arabic*)}]
\item Determine $\nmin(\sigma)$ in general and classify convex induced paths in $\Pi_n$
  (Question~\ref{q:nmin}).
\item Is $A_n$, or a nontrivial specialization, an $F$-polynomial in a cluster algebra or in a
  coefficient-bearing $T$-system?
\item Is there an analogue of Theorem~\ref{thm:component} for the reweighted $H_n$?
\item Does a canonical multidimensional frieze exist retaining the threshold labels and compatible
  local determinant relations?
\end{enumerate}

\appendix
\section{Exhaustive computation of \texorpdfstring{$\nmin(\sigma)$}{n\_min(sigma)}}\label{app:search}

For each word $\sigma$ with $2\le N\le7$ we searched, for increasing $n\ge2$, over all sequences
$v_0,\dots,v_{N-1}$ in $\Pi_n$ such that $v_t\lessdot v_{t+1}$ (resp.\ $v_t\gtrdot v_{t+1}$) is a
cover according to the sign $\sigma_{t+1}$. A sequence was accepted if the induced order on the
vertices equals the path order (a pair $s<t$ is comparable, in the direction of the word, if and only
if all signs between them agree) and no element of $\Pi_n$ outside the sequence lies between two of
its elements. The order of $\Pi_n$ is given by \eqref{eq:tetra}. The sufficient orders $n_\sigma$
were computed from the formula in Theorem~\ref{thm:embedding}.

The following independent checks were made: \eqref{eq:embed} is convex at order $2+M(\sigma)$ for
every word with $N\le8$; the $q$-continuant identity \eqref{eq:nor} holds for all $29\,932$ ordered
pairs of distinct non-adjacent endpoints across all triangulations of polygons with $4$ to $9$
vertices ($40\,588$ ordered pairs if the sides, where both sides equal $1$, are included); and
\eqref{eq:component}, Corollary~\ref{cor:monomial} and Proposition~\ref{prop:even} were tested on
random posets, Lemma~\ref{lem:stats} on all monotone triangles of orders $2$--$5$ ($2,7,42,429$ of
them), and Theorem~\ref{thm:lambda} on random matrices of orders $2$--$4$. These are checks, not
substitutes for the proofs.

Table~\ref{tab:dist} gives the distribution of $\nmin$, Table~\ref{tab:exact} the exact values for
$N\le5$, and Table~\ref{tab:loose} all orientations with $N=6,7$ for which $n_\sigma>\nmin$. The full
table for $N\le7$ is available as the plain-text ancillary file \texttt{nmin\_table.txt}.

\begin{table}[htbp]
\caption{Number of words $\sigma$ with $\nmin(\sigma)=n$ among all $2^{N-1}$ words (in parentheses:
  number with $n_\sigma=n$).}\label{tab:dist}
\centering
\begin{tabular}{@{}lcccccc@{}}
\toprule
 & $N=2$ & $N=3$ & $N=4$ & $N=5$ & $N=6$ & $N=7$\\
\midrule
$n=3$ & 2 (2) & 2 (2) & & & & \\
$n=4$ & & 2 (2) & 6 (6) & 6 (4) & 4 (0) & 2 (0)\\
$n=5$ & & & 2 (2) & 8 (10) & 16 (18) & 26 (10)\\
$n=6$ & & & & 2 (2) & 10 (12) & 22 (38)\\
$n=7$ & & & & & 2 (2) & 12 (14)\\
$n=8$ & & & & & & 2 (2)\\
\bottomrule
\end{tabular}
\end{table}

\begin{table}[htbp]
\caption{Exact minimal order $\nmin(\sigma)$ of $\Pi_n$ containing an order-convex copy of the path
  with word $\sigma$, for $N\le5$, compared with the bound
  $n_\sigma=2+\min\{M(\sigma),M(-\sigma)\}$ of Theorem~\ref{thm:embedding}. Rows with
  $n_\sigma>\nmin$ are marked by $*$.}\label{tab:exact}
\centering
\begin{tabular}{@{}clcl@{\qquad\quad}clcl@{}}
\toprule
$N$ & $\sigma$ & $n_\sigma$ & $\nmin$ & $N$ & $\sigma$ & $n_\sigma$ & $\nmin$\\
\midrule
2 & \word{+} & 3 & 3 & 5 & \word{+++-} & 5 & 5\\
2 & \word{-} & 3 & 3 & 5 & \word{++-+} & 5 & 5\\
3 & \word{++} & 4 & 4 & 5 & \word{++--} & 4 & 4\\
3 & \word{+-} & 3 & 3 & 5 & \word{+-++} & 5 & 5\\
3 & \word{-+} & 3 & 3 & 5 & \word{+-+-} & 4 & 4\\
3 & \word{--} & 4 & 4 & 5 & \word{+--+} & 5 & 4$^*$\\
4 & \word{+++} & 5 & 5 & 5 & \word{+---} & 5 & 5\\
4 & \word{++-} & 4 & 4 & 5 & \word{-+++} & 5 & 5\\
4 & \word{+-+} & 4 & 4 & 5 & \word{-++-} & 5 & 4$^*$\\
4 & \word{+--} & 4 & 4 & 5 & \word{-+-+} & 4 & 4\\
4 & \word{-++} & 4 & 4 & 5 & \word{-+--} & 5 & 5\\
4 & \word{-+-} & 4 & 4 & 5 & \word{--++} & 4 & 4\\
4 & \word{--+} & 4 & 4 & 5 & \word{--+-} & 5 & 5\\
4 & \word{---} & 5 & 5 & 5 & \word{---+} & 5 & 5\\
5 & \word{++++} & 6 & 6 & 5 & \word{----} & 6 & 6\\
\bottomrule
\end{tabular}
\end{table}

\begin{table}[htbp]
\caption{Orientations with $N=6,7$ for which $n_\sigma>\nmin$.}\label{tab:loose}
\centering
\begin{tabular}{@{}clcc@{\qquad\quad}clcc@{}}
\toprule
$N$ & $\sigma$ & $n_\sigma$ & $\nmin$ & $N$ & $\sigma$ & $n_\sigma$ & $\nmin$\\
\midrule
6 & \word{++--+} & 5 & 4 & 7 & \word{+--+-+} & 6 & 5\\
6 & \word{+--++} & 5 & 4 & 7 & \word{+---++} & 6 & 5\\
6 & \word{+---+} & 6 & 5 & 7 & \word{+----+} & 7 & 6\\
6 & \word{-+++-} & 6 & 5 & 7 & \word{-++++-} & 7 & 6\\
6 & \word{-++--} & 5 & 4 & 7 & \word{-+++--} & 6 & 5\\
6 & \word{--++-} & 5 & 4 & 7 & \word{-++-+-} & 6 & 5\\
7 & \word{+++--+} & 6 & 5 & 7 & \word{-++--+} & 6 & 4\\
7 & \word{++-+-+} & 6 & 5 & 7 & \word{-++---} & 6 & 5\\
7 & \word{++---+} & 6 & 5 & 7 & \word{-+-++-} & 6 & 5\\
7 & \word{+-+-++} & 6 & 5 & 7 & \word{-+-+--} & 6 & 5\\
7 & \word{+-+--+} & 6 & 5 & 7 & \word{--+++-} & 6 & 5\\
7 & \word{+--+++} & 6 & 5 & 7 & \word{--+-+-} & 6 & 5\\
7 & \word{+--++-} & 6 & 4 & 7 & \word{---++-} & 6 & 5\\
\bottomrule
\end{tabular}
\end{table}

\FloatBarrier


\begin{thebibliography}{99}

\bibitem{AD} R. Ahlswede and D. E. Daykin, \emph{An inequality for the weights of two families,
  their unions and intersections}, Z. Wahrscheinlichkeitstheor. Verw. Geb. \textbf{43} (1978),
  183--185.

\bibitem{Bressoud} D. M. Bressoud, \emph{Proofs and Confirmations: The Story of the Alternating Sign
  Matrix Conjecture}, Cambridge University Press, 1999.

\bibitem{CK} P. Caldero and B. Keller, \emph{From triangulated categories to cluster algebras.~II},
  Ann. Sci. \'Ec. Norm. Sup\'er. (4) \textbf{39} (2006), 983--1009.

\bibitem{CS} \.I. \c{C}anak\c{c}{\i} and R. Schiffler, \emph{Snake graph calculus and cluster
  algebras from surfaces~III: Band graphs and snake rings}, Int. Math. Res. Not. IMRN \textbf{2019},
  1145--1226.

\bibitem{CC} J. H. Conway and H. S. M. Coxeter, \emph{Triangulated polygons and frieze patterns},
  Math. Gaz. \textbf{57} (1973), 87--94, 175--183.

\bibitem{DWZ} H. Derksen, J. Weyman and A. Zelevinsky, \emph{Quivers with potentials and their
  representations~II: Applications to cluster algebras}, J. Amer. Math. Soc. \textbf{23} (2010),
  749--790.

\bibitem{DF} P. Di Francesco, \emph{An inhomogeneous Lambda-determinant}, Electron. J. Combin.
  \textbf{20} (2013), Paper P19.

\bibitem{FST} S. Fomin, M. Shapiro and D. Thurston, \emph{Cluster algebras and triangulated surfaces.
  Part~I: Cluster complexes}, Acta Math. \textbf{201} (2008), 83--146.

\bibitem{FZ4} S. Fomin and A. Zelevinsky, \emph{Cluster algebras~IV: Coefficients}, Compos. Math.
  \textbf{143} (2007), 112--164.

\bibitem{FKG} C. M. Fortuin, P. W. Kasteleyn and J. Ginibre, \emph{Correlation inequalities on some
  partially ordered sets}, Comm. Math. Phys. \textbf{22} (1971), 89--103.

\bibitem{Holley} R. Holley, \emph{Remarks on the FKG inequalities}, Comm. Math. Phys. \textbf{36}
  (1974), 227--231.

\bibitem{IMK} M. Inuma, R. Motomiya and T. Kogiso, \emph{Degree shifts between $q$-deformed friezes
  and $q$-Farey labelings for general triangulations}, preprint (2026),
  \href{https://arxiv.org/abs/2605.31333}{arXiv:2605.31333}.

\bibitem{KO} E. Kantarc{\i} O\u{g}uz, \emph{Oriented posets, rank matrices and $q$-deformed Markov
  numbers}, Discrete Math. \textbf{348} (2025), 114256.

\bibitem{KOR} E. Kantarc{\i} O\u{g}uz and M. Ravichandran, \emph{Rank polynomials of fence posets are
  unimodal}, Discrete Math. \textbf{346} (2023), 113218.

\bibitem{KW} T. Kogiso and M. Wakui, \emph{A characterization of Conway--Coxeter friezes of zigzag
  type by rational links}, Osaka J. Math. \textbf{59} (2022), 341--362.

\bibitem{MRR} W. H. Mills, D. P. Robbins and H. Rumsey, Jr., \emph{Alternating sign matrices and
  descending plane partitions}, J. Combin. Theory Ser. A \textbf{34} (1983), 340--359.

\bibitem{MGOfarey} S. Morier-Genoud and V. Ovsienko, \emph{Farey boat: Continued fractions and
  triangulations, modular group and polygon dissections}, Jahresber. Dtsch. Math.-Ver. \textbf{121}
  (2019), 91--136.

\bibitem{MGO} S. Morier-Genoud and V. Ovsienko, \emph{$q$-deformed rationals and $q$-continued
  fractions}, Forum Math. Sigma \textbf{8} (2020), e13.

\bibitem{MGOT} S. Morier-Genoud, V. Ovsienko and S. Tabachnikov, \emph{$\mathrm{SL}_2(\Z)$-tilings of
  the torus, Coxeter--Conway friezes and Farey triangulations}, Enseign. Math. \textbf{61} (2015),
  71--92.

\bibitem{MS} G. Musiker and R. Schiffler, \emph{Cluster expansion formulas and perfect matchings},
  J. Algebraic Combin. \textbf{32} (2010), 187--209.

\bibitem{MSW1} G. Musiker, R. Schiffler and L. Williams, \emph{Positivity for cluster algebras from
  surfaces}, Adv. Math. \textbf{227} (2011), 2241--2308.

\bibitem{MSW2} G. Musiker, R. Schiffler and L. Williams, \emph{Bases for cluster algebras from
  surfaces}, Compos. Math. \textbf{149} (2013), 217--263.

\bibitem{NT} W. Nagai and Y. Terashima, \emph{Cluster variables, ancestral triangles and Alexander
  polynomials}, Adv. Math. \textbf{363} (2020), 106965.

\bibitem{PRS} V. Pilaud, N. Reading and S. Schroll, \emph{Posets for $F$-polynomials in cluster
  algebras from surfaces}, preprint (2023),
  \href{https://arxiv.org/abs/2311.06033}{arXiv:2311.06033}.

\bibitem{RR} D. P. Robbins and H. Rumsey, Jr., \emph{Determinants and alternating sign matrices},
  Adv. Math. \textbf{62} (1986), 169--184.

\bibitem{Speyer} D. E. Speyer, \emph{Perfect matchings and the octahedron recurrence}, J. Algebraic
  Combin. \textbf{25} (2007), 309--348.

\bibitem{StanleyEC1} R. P. Stanley, \emph{Enumerative Combinatorics, Vol.~1}, 2nd ed., Cambridge
  University Press, 2012.

\bibitem{StanleyPoly} R. P. Stanley, \emph{Two poset polytopes}, Discrete Comput. Geom. \textbf{1}
  (1986), 9--23.

\bibitem{Striker} J. Striker, \emph{A unifying poset perspective on alternating sign matrices, plane
  partitions, Catalan objects, tournaments, and tableaux}, Adv. in Appl. Math. \textbf{46} (2011),
  583--609.

\end{thebibliography}
\end{document}